\documentclass[11pt]{amsart}

\usepackage{amssymb}
\usepackage{youngtab}
\usepackage[margin=1in]{geometry}

\usepackage[utf8]{inputenc}  
\usepackage[T1]{fontenc}
\usepackage[english]{babel}
\usepackage{amsmath,textcomp,graphicx,enumerate,multicol}
\usepackage{multirow}
\usepackage{algorithm} % Boxes/formatting around algorithms
\usepackage[noend]{algpseudocode} % Algorithms
\usepackage{stmaryrd}
\usepackage{subcaption}
\usepackage{ytableau}
\usepackage{bbm} %<-- For \mathbbm{1}
\usepackage{thmtools}   %<-- For restatable
\newcommand{\thickhline}{%
    \noalign {\ifnum 0=`}\fi \hrule height 1.25pt
    \futurelet \reserved@a \@xhline
}

\usepackage{biblatex}
\usepackage[hypertexnames=false]{hyperref}
\usepackage{cleveref}   %<--  For \Cref

\newtheorem{thm}{Theorem}[section]
\newtheorem{lem}[thm]{Lemma}
\newtheorem{cor}[thm]{Corollary }

\newtheorem{prop}[thm]{Proposition}
\newtheorem{definition}[thm]{Definition}
\newtheorem{ex}[thm]{Example}
\newtheorem{rem}[thm]{Remark}

\newcommand{\NN}{{\mathbb{N}}}
\newcommand{\ZZ}{{\mathbb{Z}}}

\newcommand{\set}[1]{\{ \,#1 \,\} }
\newcommand{\rajcode}[1]{\text{rajcode}(#1)}
\newcommand{\majcode}[1]{\text{majcode}(#1)}
\newcommand{\invcode}[1]{\text{invcode}(#1)}

\newcommand{\raj}[1]{\text{raj}(#1)}
\newcommand{\inv}[1]{\text{inv}(#1)}
\newcommand{\maj}[1]{\text{maj}(#1)}

\newcommand{\F}{\mathcal{F}}
\newcommand{\D}{\mathcal{D}}
\newcommand{\AF}{\widetilde{\mathcal{F}}}
\newcommand{\AD}{\widetilde{\D}}
\newcommand{\V}{\mathcal{V}}

\newcommand{\defn}[1]{{\color{blue} \it {#1}}} %<-- To easily make changes to format of defined words and phrases throughout the document.
\title[A note on enumerating permutations by the Rajchgot index]{A note on enumerating permutations by their Rajchgot index}

\author[Dugan]{William T. Dugan}
\address[Dugan]{Departament de Matemàtiques i Informàtica,
Universitat de Barcelona, Spain}
\email{william.dugan@ub.edu}
\urladdr{https://sites.google.com/view/william-dugan/home}
\thanks{WTD and JS were partially supported by NSF grant DMS-1855536. WTD was also partially supported by the Spanish–German project COMPOTE (AEI PCI2024-155081-2 \& DFG 541393733) as well as the Spanish project PID2022-137283NB-C21 of MI-CIU/AEI/10.13039/501100011033 / FEDER, UE.}

\author[Park]{GaYee Park}
\address[Park]{Department of Mathematics, Dartmouth College, Hanover, NH, U.S.A}
\email{gayee.park@dartmouth.edu }
\urladdr{https://sites.google.com/view/gayeepark/home}

\author[Selover]{Jesse Selover}
\email{jesse.selover@gmail.com}
\urladdr{}

\thanks{}

\date{\today}
\begin{document}

\begin{abstract}
In 2021, Pechenik, Speyer, and Weigandt introduced the Rajchgot index of a permutation in order to compute the Castelnuovo–Mumford regularity of a matrix Schubert variety $X_w$. In doing so, they initiated the study of the combinatorial properties of this statistic in relation to other well-known permutation statistics such as maj and inv. We continue this investigation into the Rajchgot index, introducing three new classes of permutations related to dominant, fireworks, and inverse valley permutations, respectively, and provide generating functions for their enumeration.
\end{abstract}

\maketitle

\section{Introduction}

%Fifth attempt:
 Given a matrix Schubert variety $X_{w}$ for $w \in S_n$, an important question proposed by Rajchgot at the intersection of algebraic combinatorics and algebraic geometry was to compute the Castelnuovo–Mumford regularity of $X_{w}$. This question was simplified by Rajchgot, Ren, Robichaux, St. Dizier, and Weigandt \cite{rajchgot_2021} to that of computing the degree of the corresponding Grothendieck polynomial $\mathfrak{G}_{w}({\bf x})$. The question was then answered completely by Pechenik, Speyer, and Weigandt \cite{pechenik_castelnuovo-mumford_2021} who showed that the Castelnuovo–Mumford regularity of $X_{w}$ is given by the quantity: 
 \begin{equation*}
 %\label{eq::raj_minus_inv}
     CM(X_w) = \raj{w} - \inv{w}
 \end{equation*}
where $\inv{w}$ is the number of inversions of $w$ and $\raj{w}$ is the \defn{Rajchgot index} of $w$, a novel permutation statistic introduced in the same paper (see Definition~\ref{def::Rajchgot_code_Rajchgot_index} below). 

The authors of \cite{pechenik_castelnuovo-mumford_2021} also initiated the study of the combinatorial properties of $\text{raj}$, both as a permutation statistic in its own right, and in relation to the well-known statistics $\text{inv}$ and $\text{maj}$. They prove, for example, that $\raj{w} \geq \inv{w}$ and $\raj{w} \geq \maj{w}$ for every permutation $w \in S_n$, meaning that $\raj{w} - \inv{w}$ as defined above, as well as the quantity $\raj{w} - \maj{w}$,

 are permutation statistics as well. In studying the combinatorial properties of $\text{raj}$, they discovered that interesting families of permutations arose by looking at the null set of these derived statistics $\raj{w} - \inv{w}$ and $\raj{w} - \maj{w}$; indeed, they proved that permutations $w$ for which $\raj{w} - \inv{w} = 0$ are exactly the \textit{dominant} permutations (see \Cref{prop::raj_equals_inv}), and permutations $\pi$ for which  $\raj{\pi} - \maj{\pi} = 0$ are exactly the $3$--$12$ avoiding permutations, which they call \textit{fireworks} permutations (see \Cref{prop::raj_equals_maj}). Moreover, permutations $\mu$ for which $\raj{\mu} - \inv{\mu} = 0$ and $\raj{\mu} - \maj{\mu} = 0$  simultaneously are exactly the \textit{inverse valley} permutations---permutations $\mu$ for which $\mu^{-1}$ is a \textit{valley} permutation (see \Cref{lem::inverse_valley_permutations}).

In this paper, we introduce three new families of permutations $w \in S_n$, for parameters $i,j,k \in \NN$: those for which $\raj{w} - \inv{w} = k$, those for which $\raj{w} - \maj{w} = k$, and those for which $\raj{w} - \inv{w} = i$ and $\raj{w} - \maj{w} = j$ simultaneously (see \Cref{def::generalized_dominant_permutations}, \Cref{def::generalized_firework_permutations}, and  \Cref{def::generalized_inverse_valley_permutations}, respectively). Each of these families provides a new graded partition of $S_n$ for which the $0$th graded piece is a familiar class of permutations (i.e.\ dominant, fireworks, and inverse valley permutations respectively) and for which the combinatorics of the higher graded pieces seems controlled.

We focus primarily on the cases $k = 1$ and $i,j \leq 1$. We call the set of permutations $w \in S_n$ for which $\raj{w} - \inv{w} = 1$ \defn{almost-dominant} permutations, and provide in Section~\ref{subsect::almost_dominant_permutations} a classification that describes exactly how these permutations are formed (\Cref{thm::classification_of_almost_dominant_perms}). The main result of the corresponding subsection is the following enumeration of these permutations for any $n \in \NN$, which generalizes a celebrated result of Bon\'a \cite{bona_1998}.

\begin{restatable*}{thm}{AlmostDominantEnumeration}
\label{thm::almost_dominant_enumeration}
    Let $\AD_n$ be the set of permutations in $S_n$ where $\raj{w} - \inv{w} = 1$. Then:
    \begin{equation}
        |\AD_n| = \binom{2n - 2}{n+1} + \binom{2n - 3}{n+1} =  Cat_{n+1}\cdot\frac{n(1+3n)}{6+2n}.
    \end{equation}
    This is the sequence \cite[\href{https://oeis.org/A265612}{A265612}]{oeis} of the OEIS. 
     
\end{restatable*}

We furthermore call the set of permutations $w \in S_n$ for which $\raj{w} - \maj{w} = 1$ \defn{almost-fireworks} permutations. Section~\ref{subsect::almost_fireworks_permuations} focuses on studying this family. We again provide a characterization of these permutations (\Cref{lem: al fw characterization}), as well as the following formula for their number.

\begin{restatable*}{thm}{AlmostFireworksEnumeration}
\label{lem::almost_fireworks_enumeration}
Let $\AF_n$ be the set of permutations $w$ in $\mathfrak{S}_n$ where $\raj{w} - \maj{w} = 1$. Then:
\begin{equation}
    |\AF_n| = nB_{n-1} - B_n.
\end{equation}
This is the sequence \cite[\href{https://oeis.org/A278677}{A278677}]{oeis} of the OEIS. 
%This is entry A278677 of the Online Encyclopedia of Integer Sequences. 
     
\end{restatable*}

In Section~\ref{sect::Generalized Valley Permutations}, we turn our attention to consider the set of permutations $w$ for which $\raj{w} - \inv{w} = i$ and $\raj{w} - \maj{w} = j$ simultaneously (for fixed $i,j \in \NN$). We call these permutations \defn{$(i,j)$-generalized inverse valley permutations} (or just \defn{generalized inverse valley permutations} if $i$ and $j$ are understood from context). We provide a description of what these permutations look like in the case that $i = 0$ and $j = 1$ (\Cref{lem::form_of_valley_permutations_0_1}), and use the transfer matrix method to find the following generating functions (as well as corresponding closed forms, see \Cref{cor::enumeration_of_almost_valley_perms}), where $V_{i,j}(x) := \sum_{n  = 1}^{\infty} |\mathcal{V}^{(i,j)}_{n} |x^n$.

\begin{restatable*}{thm}{GenFuncsAlmostValley}
    \label{thm::gen_functions_almost_valley_perms}
    We have that:
    \begin{align}
        V_{0,1}(x) &= \frac{x^3}{(2x - 1)(x - 1)}\\
        V_{1,0}(x) &= \frac{x^3}{(2x - 1)^2}\\
        V_{1,1}(x) &= \frac{x^4(3x - 2)}{(2x-1)^2(x-1)}
    \end{align}
\end{restatable*}

The proofs of the results in Section~\ref{subsect::enumeration_of_almost_valley_permutations} use a powerful new tool that we call the \textit{insertion lemma} (\Cref{lem::insertiona_lemma}), which uncovers a hidden, inductive structure behind permutations having given values of $\raj{w} - \inv{w}$ and $\raj{w} - \maj{w}$ and which we believe will be of general interest to the community. 

We also provide the recipe for a proof (\Cref{rem::proof_sketch_of_conjecture}) of the following conjecture which we leave as an open problem for the reader.

\begin{restatable*}{conj}{ConjecturedRationalGenFuncs}
 \label{conj::rational_gen_funcs}
    For all $i,j \in \NN$:
    \begin{equation}
        V_{i,j}(x) = \frac{h_{i,j}(x)}{(2x- 1)^{i+1}(x-1)^j}
    \end{equation}
    for some polynomials $h_{i,j}(x) \in \ZZ[x]$ depending on $i$ and $j$.
     
\end{restatable*}

\subsection*{Outline of Document}

In Section~\ref{sect::background}, we provide background terminology and existing results which will be familiar to many readers, but which allow the document to be a standalone reading experience. In Section~\ref{sect::Three New Families of Permutations}, we introduce the three new families of permutations that we will study for the rest of the paper. We then proceed in Section~\ref{sect::enumerative_results} to study almost-dominant and almost-fireworks permutations. Subsection~\ref{subsect::almost_fireworks_permuations} is devoted to characterizing the form of almost-fireworks permutations and enumerating them, while Subsection~\ref{subsect::almost_dominant_permutations} does the same for almost-dominant permutations. We conclude in Section~\ref{sect::Generalized Valley Permutations}, in which we characterize the $(i,j) = (0,1)$ case of generalized inverse-valley permutations (Subsection~\ref{subsect::structural_results}) and enumerate the generalized inverse-valley permutations for $(i,j) \in \{(0,1), (1,0), (1,1)\}$ using the transfer-matrix method (Subsection~\ref{subsect::enumeration_of_almost_valley_permutations}).

\section{Background}\label{sect::background} 

In this section we provide an overview of the notions needed to make this manuscript as self-contained as possible. Some readers may wish to skip to Section~\ref{sect::Three New Families of Permutations}.

\subsection{Notations and Conventions} In this paper, $\NN$ is the set of natural numbers, $S_n$ is the symmetric group on $n$ letters (for $n \in \NN$), and $p: S_n \rightarrow \NN$ is the pattern counting function on permutations. 

\subsection{Permutation Statistics}
\label{subsect::Permutation Statistics}

Recall that a \defn{permutation statistic} is a function $Y: \bigcup_{n\geq 0} S_n \rightarrow \NN$. Common examples of permutations statistics include the major index, inversion index, bounce statistic, the number of weak exceedances, the depth of a permutation, and many others.  In this paper we will only be focused on  the major index, inversion index, and Rajchgot index, so we include the definitions here. See \cite{FindStat} for a more complete list of known statistics.

\begin{definition}
    The \defn{major code} of a permutation $w \in S_n$ is the tuple $\majcode{w} = (m_1,\dots, m_n)$  where $m_i$ is: $$m_i := |\{j \geq i \, \,| \,\, w_j > w_{j+1} \}|. $$ 
The \defn{major index} of $w$ is the sum of all $m_i$ in the major code. 
\end{definition}

We remark that this is equivalent to the usual definition of major index, which is the sum of positions of the descents of $w$. A closely-related statistic is the following:

\begin{definition}
    The \defn{inversion code} of a permutation $w\in S_n$ is the tuple $\invcode{w} = (\ell_1,\dots, \ell_n)$ where: 
$$\ell_i := |\{j>i \, \,| \,\,w_j<w_i\, \}|.$$
The \defn{number of inversions} of $w$ is the sum of all $\ell_i$ and is denoted $\inv{w}$.
\end{definition}

We remark that the inversion code is sometimes referred to as the \defn{Lehmer code}. A celebrated result of MacMahon \cite{macmahon1917two} states that---for fixed $n\in \NN$---maj and inv are equidistributed over $S_n$; that is, for every $k \in \NN$, the number of $\pi \in S_n$ for which $\inv{\pi} = k$ is equal to the number of $\mu \in S_n$ for which $\maj{\mu} = k$.

The third and final statistic of interest for us is the following.

\begin{definition}[\cite{pechenik_castelnuovo-mumford_2021}]
\label{def::Rajchgot_code_Rajchgot_index}
The \defn{Rajchgot code} of a permutation $w = w_1w_2\cdots w_n \in \mathfrak{S}_n$ written in one-line notation is the tuple of nonnegative integers $\rajcode{w} =  (r_1, \ldots, r_n)$ defined as follows. For each $i$, find a longest increasing subsequence $\sigma_i$ of $w$ starting at (and including) $w_i$. Then $r_i$ is the number of letters of $w$ following $w_i$ which do not appear in the subsequence $\sigma_i$:
$$r_i := |\set{w_j \, | j > i \text{ and } w_j \not \in \sigma_i\, }|.$$
The \defn{Rajchgot index} of $w$ is the sum of the entries in its Rajchgot code: $\raj{w} := \sum_{i = 1}^{n} r_i$.
\end{definition}

\subsection{Some Families of Permutations}
\label{subsect::Some Families of Permutations}

Many interesting families of permutations arise by restricting to the permutations in $S_n$ that share some common value for a given statistic, or by restricting to permutations that avoid some common subsequence(s). We refer to \cite{Elizalde2016} for more information on (consecutive and classical) pattern avoidance in permutations. Three families of permutations that appear in this paper are the dominant permutations, fireworks permutations, and valley permutations.

\begin{definition}
    A permutation $w \in S_n$ is a \defn{dominant permutation} if it avoids the subsequence $132$.
\end{definition}

 We denote the set of dominant permutation in $S_n$ by $\D_n$. It is well-known  that the cardinality of $\D_n$ is given by the $n$th Catalan number, $Cat_n := \frac{1}{n+1}\binom{2n}{n}$, which may be seen by noting that the Rothe diagram of  a dominant permutation forms a Young diagram in its Northwest-most boxes, which in turn determines  a unique Dyck path of length $2n$ (c.f. \cite{manivel_2001}).

\begin{definition}[{\cite[Definition 3.5]{pechenik_castelnuovo-mumford_2021}}]
    A permutation $w \in S_n$ is called a \defn{fireworks permutation} if the maximum elements of the descending runs in $w$ are in increasing order. Equivalently, $w$ is a fireworks permutation if it avoids the generalized (vincular) pattern $3$--$12$.
\end{definition}

 We denote the set of fireworks permutation in $S_n$ by $\F_n$. Fireworks permutations were named by Pechenik, Speyer, and Weigandt in  \cite{pechenik_castelnuovo-mumford_2021}, and were studied prior by Claesson \cite{Claesson2001} as permutations that avoid $3$--$12$. Claesson  proved in \cite{Claesson2001} that the cardinality of the set $\F_n$ is given by the $n$th \defn{Bell number}, $B_n$, the number of set partitions of $[n]$. The bijection forms a set partition from $w \in \F_n$ by grouping the letters in each descending run into one set of the corresponding set partition \cite{pechenik_castelnuovo-mumford_2021}.

 Finally, we consider the two families of permutations defined as follows. 

\begin{definition}
    A permutation $w \in S_n$ is a \defn{valley permutation} if there exists an index $i$ such that $w_1 > w_2 > \dots > w_i < w_{i+1} < \dots < w_n$. A permutation $\pi$ is an \defn{inverse valley permutation} if $\pi^{-1}$ is a valley permutation.
\end{definition}

\subsection{Some Properties of the Rajchgot Index}

We now explain how the families of permutations in Section~\ref{subsect::Some Families of Permutations} can be thought of as arising from the permutation statistics of Section~\ref{subsect::Permutation Statistics}. Each of the following results is due to Pechenik, Speyer, and Weigandt in  \cite{pechenik_castelnuovo-mumford_2021}. They each rely on the following simple relationships between $\rajcode{w}$ and $\invcode{w}$, and $\rajcode{w}$ and $\majcode{w}$, respectively.

\begin{lem}[\cite{pechenik_castelnuovo-mumford_2021}]
\label{lem::raj_bigger_maj_and_inv}
    For any permutation $w\in S_n$ with $\rajcode{w} =  (r_1, \ldots, r_n)$, $\invcode{w} = (\ell_1,\dots, \ell_n)$, and $\majcode{w} = (m_1,\dots, m_n)$, we have $r_i \geq m_i$ and $r_i\geq \ell_i$ for every $i \in \NN$.
\end{lem}

The authors of \cite{pechenik_castelnuovo-mumford_2021} use \Cref{lem::raj_bigger_maj_and_inv} together with other properties of $\text{maj}$ and $\text{inv}$ to prove the following statements.

\begin{prop}[ {\cite[Prop.\ 3.8]{pechenik_castelnuovo-mumford_2021}}]
\label{prop::raj_equals_maj}
   Given a permutation $w \in S_n$,  we have $\raj{w} - \maj{w} = 0$ if and only if $w$ is a fireworks permutation. Furthermore, $r_i = m_i$ for all $i$. 
\end{prop}

\begin{prop}[{\cite[Prop.\ 3.2]{pechenik_castelnuovo-mumford_2021}}]
\label{prop::raj_equals_inv}
 Given a permutation $w \in S_n$, $\raj{w} - \inv{w} = 0$ if and only if $w$ is dominant. Furthermore, $\ell_i = r_i$ for all $i$.   
\end{prop}

\begin{lem}[{\cite[Lem.\ 3.12]{pechenik_castelnuovo-mumford_2021}}]
\label{lem::inverse_valley_permutations}
    A permutation $w \in S_n$ is an inverse valley permutation if and only if it is both dominant and fireworks. That is, $w$ is an inverse valley permutation if and only if $\raj{w} - \inv{w} = 0$ and $\raj{w} - \maj{w} = 0$ simultaneously.
\end{lem}

\section{Three New Families of Permutations}
\label{sect::Three New Families of Permutations}

We introduce three new families of permutations inspired by (and in analogy with) \Cref{prop::raj_equals_maj}, \Cref{prop::raj_equals_inv}, and \Cref{lem::inverse_valley_permutations}. We first note that (by \Cref{lem::raj_bigger_maj_and_inv}) $\raj{w} - \inv{w} \in \NN$ and $\raj{w} - \maj{w} \in \NN$ for any $w \in S_n$, so we can think of each of these quantities as a permutation statistic in its own right. Hence we introduce the following shorthand:
 \begin{equation}
 \label{eq::raj_minus_inv}
     I(w) := \raj{w} - \inv{w}
 \end{equation}
and:
 \begin{equation}
 \label{eq::raj_minus_inv}
     J(w) := \raj{w} - \maj{w}.
 \end{equation}

In this way we see that dominant permutations are exactly the permutations $w$ for which $I(w) = 0$, and fireworks permutations are exactly those $w$ for which $J(w) = 0$. This calls for the following natural generalizations.

 \begin{definition}
 \label{def::generalized_dominant_permutations}
     We denote by $\D^k_n$ the set of permutations:
     \begin{equation}
         \D^k_n := \{w \in S_n \, | \, I(w) = k \}
     \end{equation}
     In the case that $k = 1$, we write $\AD_n :=\D^1_n$ and we call a permutation $w \in \AD_n$ an \defn{almost-dominant} permutation.
 \end{definition}

\begin{definition}
 \label{def::generalized_firework_permutations}

     We denote by $\F^k_n$ the set of permutations:
     \begin{equation}
         \F^k_n := \{w \in S_n \, | \, J(w) = k \}
     \end{equation}
     In the case that $k = 1$, we write $\AF_n :=\F^1_n$ and we call a permutation $w \in \AF_n$ an \defn{almost-fireworks} permutation.
 \end{definition}

Finally, in analogy with \Cref{lem::inverse_valley_permutations} we study the family of permutations refined by the joint statistic $I(w) = i, J(w) = j$, which we define as follows.

 \begin{definition}
  \label{def::generalized_inverse_valley_permutations}
     We denote by $\V^{(i,j)}_{n}$ the set of permutations:
     \begin{equation}
         \V^{(i,j)}_{n} := \{w \in S_n \, | \, I(w) = i, J(w) = j \}
     \end{equation}
     We call a permutations $w \in \V^{(i,j)}_{n}$ \defn{generalized inverse valley} permutations.
 \end{definition}

 In the rest of the document, we develop structural and enumerative properties for each these families after making certain choices of the parameters $i$, $j$, and $k$. We leave as an open problem the task of enumerating these families for arbitrary parameters $i$, $j$, and $k$.

\section{Almost-fireworks and almost-dominant permutations}
\label{sect::enumerative_results}

\subsection{Almost-fireworks permutations}
\label{subsect::almost_fireworks_permuations}

In this section, we give the proof of the following theorem.

\AlmostFireworksEnumeration

We define a function $d(w,i): \F_{n-1} \times [n] \to \F_n \sqcup \AF_n$, where we take a fireworks permutation of size $n-1$ and insert $i \in [n]$ such that the resulting permutation of size $n$ is either fireworks or almost-fireworks.

Given a firework permutation $w$, let $d_1,\dots, d_k$ be the maximum elements of the descending chains of \(w\) such that $d_1 < \cdots < d_k$. For any $i = 1,\dots, n-1$ let $\ell$ be the greatest integer in  $\{2,\dots k\}$ such that $d_\ell < i$. Then define
\begin{equation}\label{eq: almost-firework}
    d(w,i) = 
\begin{cases}
i w_1 \dots w_{n-1} \mbox{ if no such $d_{\ell}$ exists, }\\
\widetilde{w}_1 \dots i \dots \widetilde{w}_{n-1} \mbox{ such that $i$ is placed directly to the left of $d_{\ell-1}$,} 
\end{cases}
\end{equation}

where $\widetilde{w}_j = w_j$ if $w_j<i$ and $\widetilde{w}_j = w_j+1$ if $w_j\geq i$.

\begin{ex}
Let $n=6$ and $w \in \F_{n-1}$ be $13245$. the maximums $d_1,d_2,d_3,d_4$ of the descent chains of $w$ are $1,3,4$ and $5$. Then we have
\begin{align*}
    &d(w,6) = 132645  & d(w,5) = 153246 & \hspace{2cm} d(w,4) = 413256\\
    &d(w,3) = 314256  & d(w,2) = 214356 & \hspace{2cm}d(w,1) = 124356
\end{align*}

\end{ex}

We first show that the function $d(w,i)$ is well-defined. In what follows, we use the hat symbol over an element in a list (e.g. $1, \ldots , \hat{i}, \ldots, n$) to mean that element $i$ is excluded from the list.

\begin{lem}\label{lem:fireworks_map_well_defined}
The function $d(w,i): \F_{n-1} \times n \to \F_n \sqcup\AF_n$ is a well-defined map.
\end{lem}

\begin{proof}

Note that in the first case, we have $d_{\ell}\geq i$ for all $\ell \in \{2,\dots, k\}$. If $d_1 < i$, then by placing $i$ in the front, the new permutation $d(w,i)$ has the descending chains with $i, d_2,\dots, d_k$ in  increasing order. 
If $ d_1\geq i$, then $d(w,i)$ has $i,d_1,\dots, d_k$ as the maxima in  increasing order. In both cases, we have $d(w,i) \in \F_n$. In the second case, we have $d(w,i)\in \AF_n$.

In the second case consider the Rajchgot code and the major code of $d(w,i)$ and $w$, respectively. Denote $s(i)$ the index of $i$ in $d(w,i)$. Let $(r_1,\dots, r_{n-1})$ and $(\widetilde{r}_1,\dots, \widetilde{r}_{s(i)},\dots, \widetilde{r}_n)$ be the Rajchgot code of $w$ and $d(w,i)$, and $(m_1,\dots,m_{n-1})$ and $(\widetilde{m}_1,\dots, \widetilde{m}_{s(i)}, \dots,\widetilde{m}_n)$ be the major code of $w$ and $d(w,i)$. We know that $i$ is placed before $d_{\ell-1}<i$. Then $d(w,i)$ has an extra descent at index $s(i)$, so $\widetilde{m}_j = m_j +1$ for $j = 1,\dots, s(i)$ and $\widetilde{m}_{j+1} = m_j$ for $j = s(i),\dots, {n-1}$. As for the Rajchgot code, let the longest ascending chains for each index $j$ in $w$ consist of all the left-to-right maxima that come after the index $j$ and consider the same ascending chains for $d(w,i)$. Then for index $j = 1,\dots, s(i)-1$ in $d(w,i)$, we need to remove just one more element, $i$, to obtain the longest ascending chain, so $\widetilde{r}_j = r_j +1$ for $j = 1,\dots, s(i)-1$. Similarly, for $s(i) < j < n-1$, we have $\widetilde{r}_{j+1} = r_j$. The ascending sequence for $i$ would be $i, d_{\ell +1}, \dots, d_k$. To obtain such an ascending sequence, we would have to remove all of the descents after index $s(i)$, which is equivalent to $\widetilde{m}_{s(i)}$, plus $d_\ell$. Then $\widetilde{r}_{s(i)} = \widetilde{m}_{s(i)} + 1$. Then we have $(\widetilde{r}_1, \dots, \widetilde{r}_n)$ and $(\widetilde{m}_1, \dots, \widetilde{m}_n)$ such that $\widetilde{r}_j = \widetilde{m}_j$ for all $j = 1,\dots, \hat{s(i)}, \dots, n$ and $\widetilde{r}_{s(i)} = \widetilde{m}_{s(i)} +1$. 
\end{proof}

From the proof of the second case, we have the following corollary and the inverse of the function $d(w,i)$.

\begin{cor}
    Let $s(i)$ be the position index of $i$ of the permutation $d(w,i) \in \AF_n$ and let $\rajcode{d(w,i)} = (r_1,\dots, r_n)$ and $\majcode{d(w,i)} =  (m_1,\dots, m_n)$. Then $r_{s(i)} \neq m_{s(i)}$.
\end{cor}

The inverse of $d(w,i)$ is the following.
\begin{equation}
f(w)=
\begin{cases}
\overline{w}_2\dots \overline{w}_n \mbox{   if $w\in \F_n$} \\
\overline{w}_1 \dots \hat{w}_{i'} \dots \overline{w}_n \mbox{   if $w \in \AF_n $ for $i' = 1 ,\dots n-1$ such that $r_{i'} \neq m_{i'}$,}
\end{cases}
\end{equation}

where $\overline{w}_j = w_j$ if $j<i'$ and $\overline{w}_j = w_j-1$ if $j>i'$.

\begin{ex}
    For $w = 413256$ in  $\F_6$, we have $f(w) = 13245$. For $w = 153246$ in $\AF_n$, $r_2 \neq m_2$, so $f(w) = 13245$.
\end{ex}

From the functions $d(w,i)$ and $f(w)$, we can characterize the almost-fireworks permutations in the following way.

%Old version of lemma:
% \begin{lem}\label{lem: al fw characterization}
%     Let $w\in \mathfrak{S}_n$ and $d_1,\dots, d_k$ be its left-to-right maxima. Then $w$ is an almost-fireworks if and only if it satisfies the following condition:(i) there exists an index $i$ such that $d_i> d_{i+1}$ and $d_i<d_j$ for $j> i+1$, (ii) $d_1,\ldots \hat{d_i}\ldots, d_k$ is an increasing sequence, (iii) $w_1\ldots \hat{d_i} \ldots w_{n}$ is in $\F_{n-1}$ with left-to-right maxima $d_1, \ldots, \widetilde{d}_i, \ldots,d_k$ where $\widetilde{d}_i$ is the element after $d_i$.
% \end{lem}

%New version of lemma:
\begin{lem}\label{lem: al fw characterization}
    Let $w\in \mathfrak{S}_n$ and $d_1,\dots, d_k$ be its left-to-right maxima. Then $w$ is an almost-fireworks permutation if and only if it satisfies both of the following conditions: 
    \begin{enumerate}
        \item[(i)] there exists an index $i$ such that $d_i> d_{i+1}$ and $d_i<d_j$ for $j> i+1$, 
        \item[(ii)] $w_1\ldots \hat{d_i} \ldots w_{n}$ is in $\F_{n-1}$ with left-to-right maxima $d_1, \ldots, d_{i-1}, \widetilde{d}_i, d_{i+1}, \ldots,d_k$ where $\widetilde{d}_i$ is the element after $d_i$.
    \end{enumerate}
\end{lem}

\begin{proof}
    Let $w\in \AF_{n}$. Then $w$ is obtained from $d(w',i)$ for some $w'\in \F_{n-1}$ and $i\in 1,\dots, n-1$. Such $w'$ satisfies the condition (ii). Let $d(w',i) = w = \widetilde{w}_1\dots \widetilde{w}_{s(i)}\dots \widetilde{w}_{n-1}$, where $\widetilde{w}_j = w_j$ for $w_j<i$ and $\widetilde{w}_j = w_j + 1$ if $w_j \geq i$ and $\widetilde{w}_{s(i)} = i$. Then by the construction of $d(w,i)$, $i= \widetilde{w}_{s(i)}$ is a new left-to-right maxima in place of $d_{\ell-1}$ that satisfies the condition (i). 

    For the other direction, let $w\in \mathfrak{S}_n$ satisfy the two conditions and $s(i)$ be the index in $w'$ of $d_i$, i.e.\ $d_i = w_{s(i)}$. We show that such $s(i)$ is the index such that $r_{s(i)} = m_{s(i) } +1$ and $r_j = m_j$ for all other $j$ in $1, \dots, n-1$. We consider the subsequence of $w$, $w^{(j)} = w_jw_{j+1}\cdots w_n$. Note that both the major index and Rajchgot index of $w_j$ as an element in $w$ are equivalent to the values as an element in the subsequence $w^{(j)}$. We know that every $w^{(j)}$ for $j > s(i)$ are firework permutations by the condition (ii), so $r_j = m_j$ for all $j> s(i)$. For $w^{s(i)}$, we have $w_{s(i)}$ as the first left-to-right maxima of the subsequence. Also we know that $w_{s(i)} = d_i$ of $w$, so by condition (i), such $d_i$ is greater than exactly one left-to-right maximum, $d_{i+1}$. Then for its increasing sequence, we need to eliminate all elements of the descents, in particular the smaller element, leaving all the $d_j$ for $j\geq i$. Plus, we also need to eliminate $d_{i+1}$ because $d_i>d_{i+1}$, so its rajcode is $r_{s(i)} = m_{s(i)} +1$. For the case $w^{(j)}$ where $j<s(i)$, the increasing sequence of the first element of each $w^{(j)}$ eliminates all of the descents as well. However, by condition (ii), we know that the element right after $w_{s(i)}$, denoted by $\widetilde{d}_i$, satisfies the condition $w_j<\widetilde{d}_i <  d_\ell$ for $j<s(i)$ and $\ell > i$. Then for the increasing sequence of $w_j$, we can replace the elimination of $\widetilde{d}_i$ with $d_i$, which would give a rajcode $r_{j} = m_j$ for all $1\leq j< s(i)$. 
\end{proof}

\begin{rem}
    We remark that \Cref{lem::almost_fireworks_enumeration} may be seen as a ``single-occurrence'' extension of the result that ($3$--$12$)-avoiding permutations are in bijection with set partitions, due originally to Claesson in the seminal paper \cite{Claesson2001}. This observation suggests a further investigation into the structure of other single-occurrence generalizations of the generalized patterns that Claesson investigated, such as those in bijection with involutions in $S_n$ and Motzkin paths of length $n$.
\end{rem}

\subsection{Almost-dominant permutations}
\label{subsect::almost_dominant_permutations}

The main result of this subsection is the following.

\AlmostDominantEnumeration

In what follows, for $\pi \in S_n$ we use the convention $p_{\pi}: S_{\infty} \rightarrow \NN$ to denote the pattern-counting function of $\pi$. That is, $p_{\pi}(w)$ is equal to the number of occurrences of the pattern $\pi$ in $w$.

\begin{lem}
\label{thm::classification_of_almost_dominant_perms}
    Let $w \in S_n$. Then $w$ is almost-dominant if and only if either $p_{134\ldots(k+2)2}(w) = 1 $ or (exclusively) $p_{1(k+2)23\ldots(k+1)}(w) = 1$, where $k := p_{132}(w)$.
\end{lem}

\begin{proof}
Let $w = w_1\ldots w_n \in S_n$ and to fix notation let
$(\ell_1, \ldots , \ell_n)$ be the inversion code of $w$. Set
$\rajcode{w} =  (r_1, \ldots , r_n)$.
    
    Let us first assume that $w$ is almost-dominant. Hence $\raj{w} = \inv{w} + 1$
and so there exists a unique index $i \in \{1, \ldots , n \}$ such that
$r_i = \ell_i + 1$. This means that any longest increasing subsequence starting
at $w_i$ must exclude exactly one element that is not an inversion of $w_i$. In
particular, $w$ has $k$ $132$ patterns for some $k \geq 1$, each of which
has the same value $t_1 := w_i$ as the ``1'' in ``132''. Let $(t_1,t_3, t_2)$
be the letters of the unique $132$ pattern of $w$ for which $t_3$ is maximal
in value among all ``3''s and $t_2$ is maximal in index among all ``2''s. Since
every longest increasing subsequence of $w$ starting at $w_i$ must exclude only
one letter greater than $t_1$, it follows that exactly one of $t_3$ or $t_2$ is
excluded from any longest increasing subsequence.

Assume without loss of generality that $t_3$ is the letter excluded from a
longest increasing subsequence (the other case is the transpose).
Then
every letter whose index is between $t_1$ and $t_2$ and whose value is between
$t_1$ and $t_3$ must be part of every longest increasing subsequence starting at
$t_1$ and including $t_2$. In particular, these letters (including \(t_1, t_3,\) and \(t_2\)) form the pattern
$1(k+2)23\ldots (k+1)$. Since this \(1(k+2)23\ldots (k+1)\) pattern already has \(k\)
occurrences of the sub-pattern \(132\), there may not be any \(132\) patterns in \(w\)
involving any different indices. Thus, \(p_{1(k+2)23\ldots (k+1)}(w) = 1\).

 For the other direction, suppose that $w$ is a permutation for which $p_{132}(w) = k$ and either  $p_{1(k+2)23...(k+1)}(w) = 1$ or $p_{134...(k+2)2}(w) = 1 $. Let $(t_1,t_3, t_2)$ be the letters of  the unique $132$-subsequence of $w$ for which $t_3$ is maximal in value among all ``3''s and $t_2$ is maximal in index among all ``2''s. In the case that $p_{1(k+2)23...(k+1)}(w) = 1$, then in particular every $132$-subsequence in $w$ is forced to occur as part of the $1(k+2)23...(k+1)$-subsequence, and so $t_3$ is the value of the ``k+2'' in the sequence and $t_2$ is the value of the ``k+1''. Let $i$ be the index of $t_1$. We claim that $t_3$ is the only letter whose index is greater than $i$ and whose value is greater than $w_i$ that is excluded from any longest increasing subsequence starting at $w_i$. Indeed, let $a$ be another letter of $w$ whose index is greater than $i$ and whose value is greater than $w_i$.

 \underline{Case 1:} Suppose the index of $a$ is less than the index of $t_3$. Then if $a < t_2$ we have that $(a, t_3, t_2)$ is an additional $132$-subsequence, contradicting that there are exactly $k$ $132$-subsequences. Similarly if $t_2 < a < t_3$, then $(t_1, a, t_2)$ is an additional $132$-subsequence. Otherwise, it must be the case that $a > t_3$, but then $(t_1, a, t_3)$ is a $132$-subsequence.

\underline{Case 2:} Suppose the index of $a$ is in between the index of $t_3$ and the index of $t_2$. If $a < t_3$, then $(t_1, t_3, a)$ is a $132$-subsequence. If $a > t_3$, then $(t_1, a, t_2)$ is a $132$-subsequence. 

\underline{Case 3:} Suppose the index of $a$ is greater than the index of $t_2$. If $a < t_3$, then $(t_1, t_3, a)$ is an additional $132$-subsequence. Otherwise $a > t_3$ and consequently $a$ is part of the increasing sequence $23...(k+1)a$. 

 By exhaustion of cases, $a$ must either be part of the increasing subsequence (in which case it does not contribute to $\raj{w}$) or else it must have an index less than $i$ or a value less than $t_1$. Hence there is exactly one letter greater than $t_1$ that is not an inversion yet excluded from any longest increasing sequence starting at $t_1$, and consequently $\raj{w} = \inv{w} + 1$.

 The argument works \emph{mutatis mutandis} in the case that $p_{134...(k+2)2}(w) = 1 $, with $t_2$ being the letter excluded from any longest increasing subsequence instead of $t_3$.
\end{proof}

\begin{lem}
\label{lem::enumeration_of_T_n_k}
    For $k \in \NN$, let $T_{n,k}$ denote the set:
    $$T_{n,k} := \{ w \in S_n \, | \, p_{132}(w) = k \text{ and }  p_{134\ldots(k+2)2}(w) = 1\} $$
    and let $U_k$ denote the set
    $$U_{n,k} := \{ w \in S_n \, | \,p_{132}(w) = k \text{ and }  p_{1(k+2)23\ldots(k+1)}(w) = 1\}$$
    Then 
    \begin{equation}
        |T_{n,k}| = |U_{n,k}| =  \binom{2n - 2 - k}{n - 2 - k}. 
    \end{equation}
\end{lem}

Note in particular that when $k = 1$ then $1(k+2)23\ldots(k+1) = 134\ldots(k+2)2 = 132$ and we recover the formula for the number of permutations in $S_n$ having exactly one $132$-subsequence due to B\'ona (see \cite[Theorem 5]{bona_1998}).

\begin{figure}[H]
\centering
     \begin{subfigure}[normal]{0.3\textwidth}
    \centering
    \includegraphics[width=0.9\textwidth]{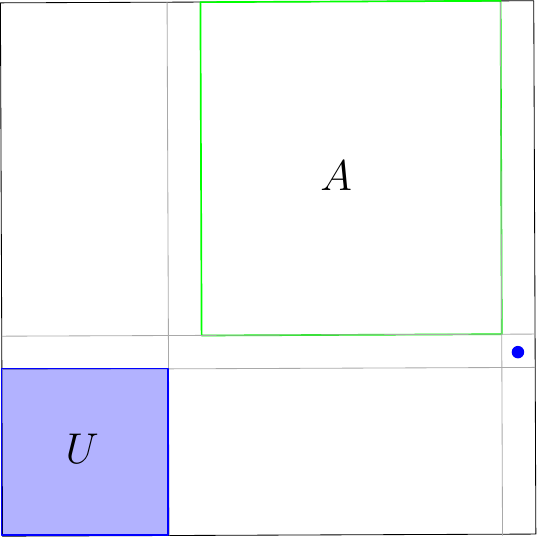}
    \caption{}
    \label{fig: n before}
    \end{subfigure}
    \quad
     \begin{subfigure}[normal]{0.3\textwidth}
    \centering
    \includegraphics[width=0.9\textwidth]{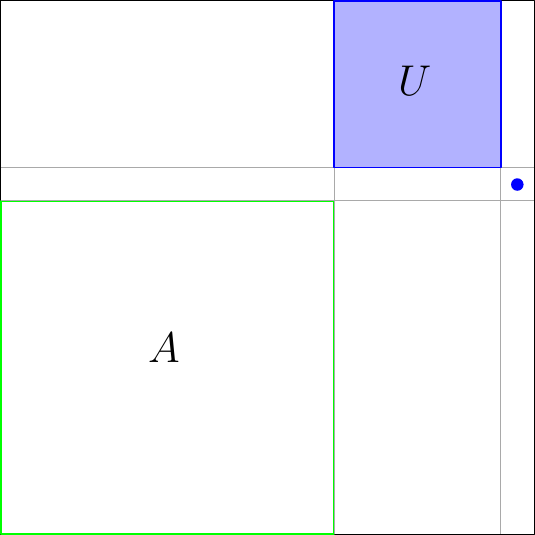}
    \caption{}
    \label{fig: n after}
    \end{subfigure}
    \quad
    \begin{subfigure}[normal]{0.3\textwidth}
    \centering
    \includegraphics[width=0.9\textwidth]{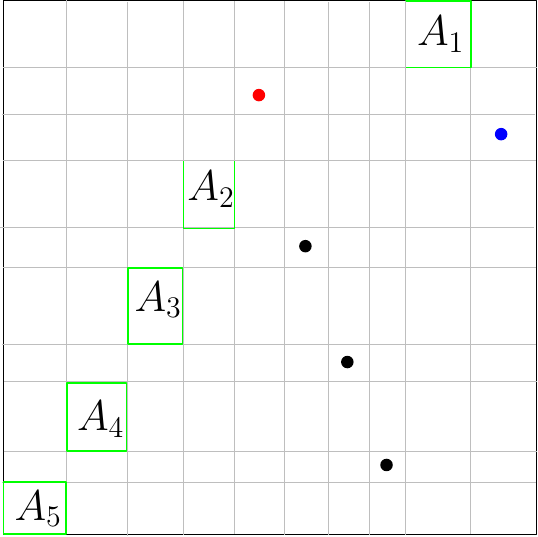}
    \caption{}
    \label{fig: inbetween}
    \end{subfigure}
    \caption{Permutations in \(U_{n,3}\) fall into three cases: (a) A permutation with $n$ before the \(15234\) pattern (b) A permutation with $n$ after the \(15234\) pattern (c) A permutation where \(n\) is part of the \(15234\) pattern. Blocks labeled \(A\) are dominant permutation matrices, and blocks labeled \(U\) are almost-dominant permutation matrices.}
    \label{fig: almost dom}
\end{figure}

\begin{proof}[Proof sketch]
    Let $k \in \NN$ be fixed but arbitrary, and let $U_k(x)$ be the generating function:
    $$U_k(x) := \sum_{n \geq 1} \left|U_{n,k}\right|x^n.$$  It suffices to prove
    the statement for $U_{n,k}$ as the transpose map bijects it to \(T_{n,k}\).

    As in B\'ona \cite{bona_1998} there are three cases for the structure of a
    permutation \(w\) in \(U_{n,k}\). The value \(n\) occurs either before the
    indices of the \(1(k+2)23\ldots(k+1)\) pattern, after them, or as the
    \(k+2\) of the pattern. The first two cases follow the proof of B\'ona's result: \(w\) is the concatenation of a dominant permutation, the letter \(n\), and an almost-dominant permutation at appropriate levels (see \Cref{fig: almost dom} (a) and (b)).
    In the
    latter case (see \Cref{fig: almost dom} (c)), \(w\) is built from \(k+2\)
    dominant permutations interspersed with the pattern.

    We therefore have the functional equation
    \begin{equation}
        U_k(x) = x^{k+2}C(x)^{k+2} + 2xC(x)U_k(x)
    \end{equation}
    where $C(x)$ is the generating function of the dominant permutations (or Catalan numbers), namely
    $$C(x) := \frac{1  - \sqrt{1 - 4x}}{2x}.$$ 
    A routine manipulation of generating functions and coefficient extraction proves the result.
\end{proof}

We are now able to prove \Cref{thm::almost_dominant_enumeration}.

\begin{proof}[Proof of \Cref{thm::almost_dominant_enumeration}]
     By \Cref{thm::classification_of_almost_dominant_perms}, it follows that 
    \begin{equation}
        \AD_n = T_{n,1} \sqcup \left(\bigsqcup_{k = 2}^n \left(T_{n,k} \sqcup U_{n,k}\right) \right)
    \end{equation}
    As all of the unions involved are disjoint, it follows that:
    \begin{align*}
        |\AD_n| &= |T_{n,1}| + \sum_{k = 2}^{n}\left(|T_{n,k}| + |U_{n,k}| \right) = |T_{n,1}| + 2\sum_{k = 2}^{n}|T_{n,k}|.
    \end{align*}
    Which by \Cref{lem::enumeration_of_T_n_k} simplifies to:
    \begin{equation*}
        |\AD_n| = \binom{2n - 3}{n-3} + 2\sum_{k = 2}^{n}\binom{2n - 2 - k}{n - 2 - k}.
    \end{equation*}
    An application of the hockey-stick identity of binomial coefficients, Pascal's triangle recursion, and symmetry of binomial coefficients proves the result. 
\end{proof}

\section{Generalized Inverse Valley Permutations}
\label{sect::Generalized Valley Permutations}

While the structure of permutations $\pi \in S_n$ having a fixed $I(\pi)$ or a fixed $J(\pi)$ becomes increasingly complicated for larger $n$, it turns out that looking at the joint distribution $\pi \in S_n$ having both a fixed $I(\pi)$ and a fixed $J(\pi)$ is more readily accessible. We denote the set of such permutations as:
$$\mathcal{V}^{(i,j)}_{n} := \set{\pi \in S_n \, | \, I(\pi)= i, J(\pi) = j},$$ 
and define $V_{i,j}(x) := \sum_{n  = 1}^{\infty} |\mathcal{V}^{(i,j)}_{n} |x^n$. Recall that we refer to permutations in the set $\mathcal{V}^{(i,j)}_{n}$ for some $n$ as \defn{$(i,j)$-generalized inverse valley permutations} (\Cref{def::generalized_inverse_valley_permutations}).

\subsection{Structural Results}
\label{subsect::structural_results}

\begin{figure}
    \centering
    \includegraphics[width=0.5\linewidth]{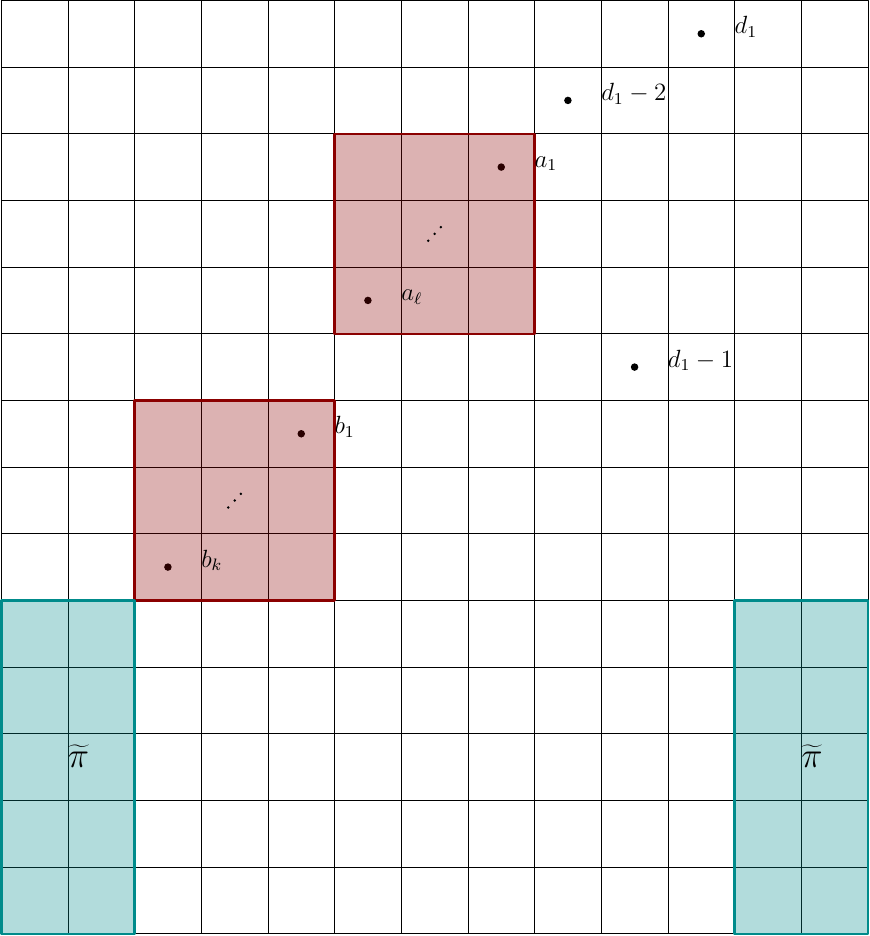}
    \caption{The structure of permutations $\pi \in \mathcal{V}_{0,1}^{(n)}$ described in Lemma~\ref{lem::form_of_valley_permutations_0_1}.}
    \label{fig::structure_of_permutations_in_V_0_1}
\end{figure}

\begin{lem}
\label{lem::form_of_valley_permutations_0_1}
    Let $\pi \in S_n$ with ${d_1, d_2, \dots, d_p}$ the maxima of the descending runs of $\pi$. Then $\pi \in \mathcal{V}_{0,1}^{(n)}$ if and only if $\pi$ has the form:
    \begin{equation}
        \pi = d_1(d_1 - 2)a_1\dots a_{\ell}(d_1 - 1)b_1b_2\dots b_{k}\cdot \widetilde{\pi}
    \end{equation}
    where $\cdot$ is concatenation, $\set{a_1, \dots ,a_{\ell}}$ and $\set{b_1, \dots ,b_{\ell}}$ are (possibly empty) sets of letters such that $(d_1 - 2)>a_1>a_2>\dots> a_{\ell}$ and $(d_{1}-1)>b_1>b_2>\dots> b_{k}$, and $\widetilde{\pi}$ is an inverse valley permutation on the letters  strictly bigger or strictly smaller than all previous letters used; see Figure~\ref{fig::structure_of_permutations_in_V_0_1}
\end{lem}

\begin{figure}
    \centering
    \includegraphics[width=\linewidth]{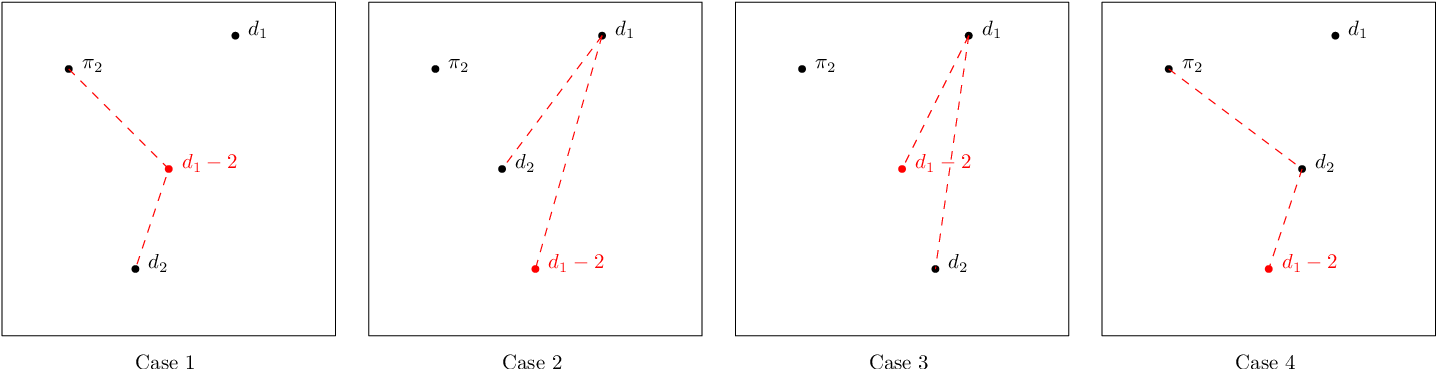}
    \caption{In the proof of Lemma~\ref{lem::form_of_valley_permutations_0_1}, there are four possibilities for the placement of letter $d_1 - 2$  when $\pi_2 \neq d_1 - 2$, but each of them yields a forbidden substructure, as shown in red.}
    \label{fig::four_cases_in_almost_valley_structure_proof}
\end{figure}

\begin{proof}
    We begin by observing that any $\pi \in S_n$ of the form described necessarily belongs to $\mathcal{V}_{0,1}^{(n)}$. Indeed, if $d_1 > d_1 - 1 < d_3 < \dots < d_p$ are the maxima of the decreasing runs of $\pi$ and $d_1 < d_3$, then $\pi$ is $132$-avoiding (and so $\raj{\pi} - \inv{\pi} = 0$ by Proposition~\ref{prop::raj_equals_inv}). Moreover, this arrangement of the $d_i$'s ensures that $d_1$---$(a_{\ell})(d_1 - 1)$  (or $d_1$---$(d_1 - 2)(d_1 - 1)$, if the set of $a_i$'s is empty) is the only occurrence of a $3$--$12$. Hence it follows that $\rajcode{\pi} - \majcode{\pi} = (1,0,\dots, 0)$, and so $\raj{\pi} - \maj{\pi} = 1$. 

    Now we prove the converse. If $\pi \in \mathcal{V}_{0,1}^{(n)}$, then in particular $\raj{\pi} - \maj{\pi} = 1$ so by Lemma~\ref{lem: al fw characterization} we know there exists an index $i$ such that $d_i> d_{i+1}$ and $d_i<d_j$ for $j> i+1$.   We claim that $i$ must be $1$. To see this, assume towards a contradiction that $i \geq 2$.  In this case we must have $d_{i-1} < d_{i} > d_{i + 1}$. There are then two possibilities: either $d_{i+1} > d_{i-1}$ or $d_{i+1} < d_{i-1}$. In the former case, the sequence $d_{i-1} < d_{i} > d_{i+1}$ forms a $132$ pattern, contradicting the fact that $\raj{\pi} - \inv{\pi} = 0$. In the latter case, we have that $d_{i} > d_{i + 1}$ and $d_{i-1} > d_{i+1}$ simultaneously, contradicting  Lemma~\ref{lem: al fw characterization} (ii). 

    Next, we show that $\pi_2$ must equal $d_1 - 2$. On the one hand, if $\pi_2 = d_1 - 1$, then for $d_2$ to be the maximum of a decreasing run and simultaneously be less than $d_1$ (which we know from the previous paragraph), there must be a $\pi_3$ between $\pi_2$ and $d_2$ and it must be that $\pi_2 > \pi_3$. But in this case $d_1$--$\pi_2d_2$ and $\pi_2$--$\pi_3d_2$ each form a $3$--$12$ pattern with a different `$3$'. This implies that $J(\pi) \geq 2$ by Lemma~\ref{lem: al fw characterization}, a contradiction.

    On the other hand, if $\pi_2 < d_1 - 2$, then since $\pi$ is a permutation there must be some letter with the value $d_1 - 2$, and there are four possible places for it in relation to $d_1$, $\pi_2$, and $d_2$ (see Figure~\ref{fig::four_cases_in_almost_valley_structure_proof}). In the first and fourth cases, the placement of the letter $d_1 - 2$ yields a $132$ pattern, giving $I(\pi) \geq 1$ (a contradiction); in the second and third cases, the placement of $d_1 - 2$ yields two $d_i$'s inverted with $d_1$ (contradicting Lemma~\ref{lem: al fw characterization}  (i)).

    So far we have shown that $\pi_1 = d_1, \pi_2 = d_1 - 2$, and $d_2 = d_1 - 1$. It remains to show that the letters in between these values have the structure claimed. First, we note that if both of the subwords $a_1 \dots a_{\ell}$ and $b_1 \dots b_{k}$ are nonempty, then it must be the case that all $b_{j}$'s occur below all $a_i$'s; indeed, if there exists some $b_j$ above some $a_i$, then $a_id_2b_j$ is a $132$, contradicting $\raj{\pi} - \inv{\pi} = 0$. Secondly, we argue that the letters following the last $b_k$ must be an inverse valley permutations on the letters $\{i \in [n] \, | \, i > d_1 \text{ or } i < b_k \}$. The fact that these letters must form an inverse  valley permutation is clear: since $\pi$ already has an occurrence of $3$--$12$, the letters appearing after the last $b_k$ must have no occurrences of $3$--$12$ nor any occurrences of $132$. This is exactly the definition of an inverse valley permutation. Moreover, suppose towards a contradiction that some letter $v$ occurs after $b_k$, but has value $b_k < v < d_1$. Since $v$ is not part of the descending run following $d_2$ (as otherwise it would just be another $b_j$ for some $j$), $v$ must be the start of a new descending run of letters. However, this means that there are two $d_i$'s inverted with $d_1$, contradicting Lemma~\ref{lem: al fw characterization} and the first paragraph of this proof.

    Having exhausted all cases (and the reader), we finish the proof. %This line (and this comment) are an Easter egg for Christian Stump.
\end{proof}

\begin{ex}
\label{ex::example_of_permutations_in_V_0_1}
    For $n = 6$, the structure imposed on permutations in $\mathcal{V}^{(n)}_{0,1}$ by Lemma~\ref{lem::form_of_valley_permutations_0_1} gives rise to $15$ permutations, which can be seen in Figure~\ref{fig::Rothe_diagrams_of_perms_in_V_{0,1}^6}.  
\end{ex}

\subsection{Enumeration of Some Families of Generalized Inverse Valley Permutations}
\label{subsect::enumeration_of_almost_valley_permutations}

In this section we will rely heavily on the fact that any permutation may be built by recursively  appending a final letter. Given $\pi \in S_n$, and $k \in [n+1]$, define $(\pi \leftarrow k)$ as the permutation $\sigma \in S_{n+1}$ whose last letter is $k$ and whose letters $\sigma_i$ for $i < n+1$ are defined via:
\begin{equation*}
    \sigma_i = \begin{cases}
        \pi_i & \text{if } \pi_i < k\\
        \pi_i + 1 & \text{if } \pi_i \geq k.
    \end{cases}
\end{equation*}
As an example, the permutation $\pi = 15243$ may also be written as $\pi = (1423 \leftarrow 3)$. Similarly, the permutation $\pi = 54321$ may be written $\pi = (1 \leftarrow 1 \leftarrow1 \leftarrow1 \leftarrow 1)$. 

It turns out that $I(\pi)$ and $J(\pi)$ behave well under appending a new final letter. In the following lemma, for $\pi \in S_n$ and $v \in [n]$, we will let $g_{\pi}(v)$ be the smallest possible value of a longest increasing subsequence of $\pi$ beginning at $\pi_v$. 

%An insertion lemma due to AI.
\begin{lem}
    \label{lem::insertiona_lemma}
    Consider $\pi \in S_n$, and let $k \in [n+1]$ be fixed. Let $\Delta I := I(\pi \leftarrow k) - I(\pi)$ and $\Delta J := J(\pi \leftarrow k) - J(\pi)$ be the change of $I$ (respectively $J$) after appending $k$. Then:
    \begin{equation}
    \label{eq::Delta_I_Delta_J}
        (\Delta I, \Delta J) = \begin{cases}
            (k-1, 0) & \text{if } k \leq \pi_n \\
            (e_k, e_k + n + 1 - k) & \text{if } k > \pi_n, 
        \end{cases}
    \end{equation}
    where $e_k := \#\set{s\in [n] : \pi_s < k \text{ and } g_{\pi}(\pi_s) \geq k} =  \#\set{v\in [n] : v < k \text{ and } g_{\pi}(v) \geq k}$.
\end{lem}

\begin{proof}
    We begin by defining $\rho_k(\pi)$ to be the number of indices $i$ of $\pi$ where none of the possible longest increasing sequences beginning with $\pi_i$  increase after appending the new final letter $k$. By definition, it then follows immediately that:
    \begin{equation*}
        \raj{\pi \leftarrow k} = \raj{\pi} + \rho_k(\pi).
    \end{equation*}
    On the other hand, we may observe that:
    \begin{equation*}
        \inv{\pi \leftarrow k} = \inv{\pi} + (n + 1 - k),
    \end{equation*}
    since appending $k$ to $\pi$ will create exactly $(n + 1 - k)$ inversions, and:
    \begin{equation*}
        \maj{\pi \leftarrow k} = \maj{\pi} + n\cdot \mathbbm{1}_{\{k \leq \pi_n\}},
    \end{equation*}
    since appending $k$ to $\pi$ will either add one descent (which is counted in all $n$ indices of $\majcode{\pi}$) or it will not (here we use $\mathbbm{1}_S$ to be the indicator function over the set $S$). Hence we compute:
    \begin{align}
        \Delta I &:= I(\pi \leftarrow k) - I(\pi) \nonumber\\ 
        &= \raj{\pi \leftarrow k} - \inv{\pi \leftarrow k} - \raj{\pi} + \inv{\pi} \nonumber\\
        &=\rho_k(\pi) - (n + 1 - k) \label{eq::Delta_I}
    \end{align}
    after cancellations. Similarly:
    \begin{align}
        \Delta J &:= J(\pi \leftarrow k) - J(\pi) \nonumber\\
        &= \raj{\pi \leftarrow k} - \maj{\pi \leftarrow k} - \raj{\pi} + \maj{\pi} \nonumber\\
        &=\rho_k(\pi) - n\cdot \mathbbm{1}_{\{k \leq \pi_n\}}. \label{eq::Delta_J}
    \end{align}
    Consequently, understanding $\Delta I$ and $\Delta J$ comes down to understanding the value of $\rho_k(\pi)$. We consider two cases.

    First, suppose that $k \leq \pi_n$. In this case, the new final letter of $(\pi \leftarrow k)$ is bigger than the old final letter (in $\pi$). Consider $i \in [n]$ and a longest increasing subsequence beginning with $\pi_i$. If $\pi_i \geq k$, then any longest increasing subsequence starting with $\pi_i$ cannot use $k$, so no longest increasing sequence may be lengthened. On the other hand, if $\pi_i < k$, then any longest increasing subsequence starting at $\pi_i$ that could use $k$ could instead use $\pi_n$ (since $\pi_n \geq  k$), so again any longest increasing subsequence beginning at $\pi_i$ may not be lengthened. Hence every index contributes to $\rho_k(\pi)$, and so $\rho_k(\pi) = n$. Thus, substituting into equation~\eqref{eq::Delta_I}:
    \begin{equation*}
        \Delta I = n - (n+1 - k) = k-1
    \end{equation*}
    and substituting into equation~\eqref{eq::Delta_J}:
    \begin{equation*}
        \Delta J = n - \mathbbm{1}_{\{k \leq \pi_n\}} = 0.
    \end{equation*}

    Next, suppose that $k > \pi_n$. In this case, note that every letter whose value exceeds $k$ will necessarily contribute to $\rho_k(\pi)$, and that there are exactly $n + 1 - k$ such letters. Of the remaining letters $S \subseteq [n]$, a sequence beginning at $\pi_s$ for $s \in S$ can be extended using $k$ exactly when the smallest possible  last value among all candidate longest increasing subsequences beginning at $\pi_s$ is less than $k$. Hence, by contrapositive, $s\in S$ contributes to $\rho_k(\pi)$ exactly when $k \leq g(\pi_s)$. The number of such indices is exactly the value $e_k$ defined in the lemma statement (since an index $s$ belonging to $S$ implies that $\pi_s < k$). Hence, substituting again into equations~\eqref{eq::Delta_I} and \eqref{eq::Delta_J}, we get:
    \begin{equation*}
        \Delta I = (n + 1 - k) + e_k - (n+1 - k) = e_k
    \end{equation*}
    and:
    \begin{equation*}
        \Delta J = (n+1 -k) + e_k - n\cdot \mathbbm{1}_{\{k \leq \pi_n\}} = (n+1 -k) + e_k 
    \end{equation*}
\end{proof}

We will refer to insertions $(\pi \leftarrow k)$ for $k > \pi_n$ as \defn{upper insertions} and insertions of the form $(\pi \leftarrow k)$ for $k \leq \pi_n$ as \defn{lower insertions}. To make the upcoming proofs easier to parse, we will also denote upper insertions by barred letters of lower insertions. For example, we define $\pi \leftarrow \overline{k} := \pi \leftarrow |\pi| - k + 2$. This way $12\dots n = 1 \leftarrow \overline{1} \dots \leftarrow \overline{1}$ in the same way that $n\dots21 = 1 \leftarrow 1 \dots \leftarrow 1$.

\begin{rem}
    \label{rem::using_blob_diagrams_to_compute_e_k}
   The function $g_{\pi}$ may also be understood via the blob diagrams introduced in \cite{pechenik_castelnuovo-mumford_2021}. If $(B_{\ell}, B_{\ell + 1},\dots, B_n)$ are the blobs of a permutation $\pi$, then  $g_{\pi}(v)$ may be obtained algorithmically as follows. First, start in the blob $B_p$ containing $v$, and select $v_2 \in B_{p+1}$ to be the minimal element in $B_{p+1}$ larger than $v$,  $v_3 \in B_{p+2}$ to be the minimal element in $B_{p+2}$ larger than $v_2$, and so on. The final element of this sequence will be the minimal element of $B_m$ larger than $v_{m - p -1}$; then $g_{\pi}(v)$ is exactly the column label of $v_{m - p -1}$ in $B_m$. 
\end{rem}
    
\begin{figure}
    \centering
    \includegraphics[width=\linewidth]{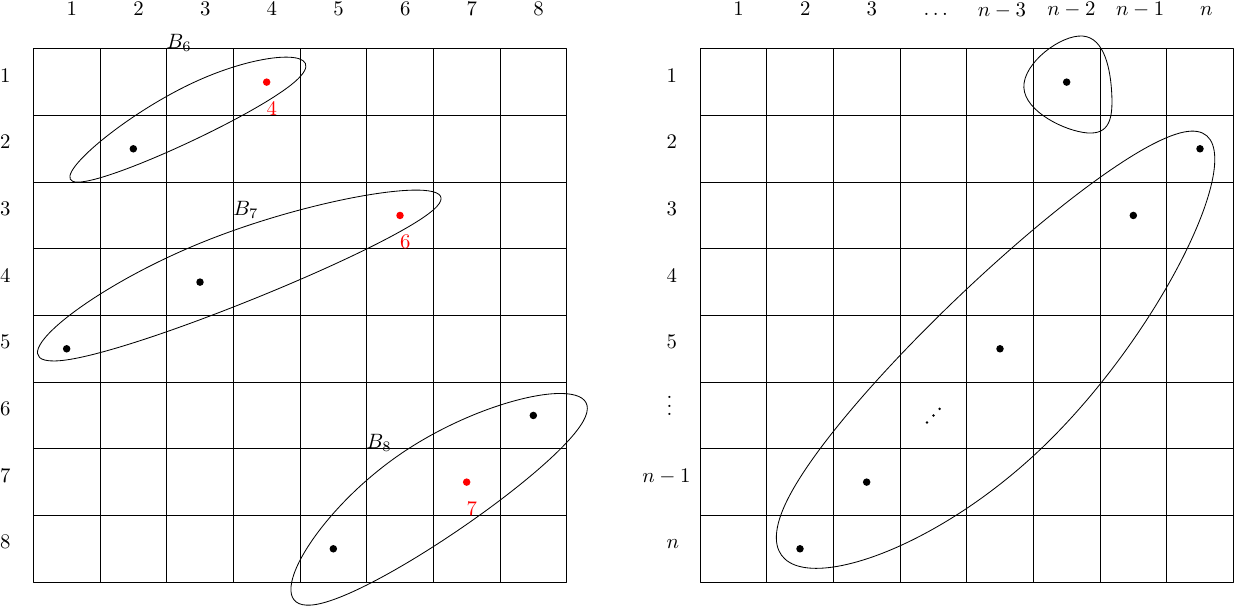}
    \caption{Left: Computing $e_6 = 1$ in Example~\ref{ex::example_of_insertion_lemma}. The only value $v < 6$ for which $g_{\pi}(v) \geq 6$ is $v = 4$, for which we compute $g_{\pi}(4) = 7$ since $7$ is the minimum final value among all final values of longest increasing sequences beginning at $4$. Right: the blob diagram of the permutation $\mu = 132 \leftarrow 1 \leftarrow 1 \leftarrow  \dots \leftarrow 1 $ from the proof of \Cref{thm::gen_functions_almost_valley_perms}.}
    \label{fig::example_of_e_k_using_blob_diagrams}
 \end{figure}

\begin{ex}
\label{ex::example_of_insertion_lemma}
    Consider $\pi = 42631875$. Then $\raj{\pi} = 21$, $\inv{\pi} = 11$, and $\maj{\pi} = 21$. Hence $I(\pi) = 10$ and $J(\pi) = 0$. Since the final letter of $\pi$ is $5$, inserting new final values less than or equal to $5$ will either change only $I$, or neither $I$ nor $J$. For example $\nu = \pi \leftarrow 4 = 527319864$, which has $\raj{\nu} = 29$, $\inv{\nu} = 16$, and $\maj{\nu} = 29$, so:
    $$(\Delta I, \Delta J) = (3,0),$$
     as predicted by Lemma~\ref{lem::insertiona_lemma}. On the other hand, appending new final values strictly greater than $5$ have the ability to change both $I$ and $J$, just $J$, or neither $I$ nor $J$.  For example, $\sigma = (\pi \leftarrow 6) = 427319856$ has $\raj{\sigma} = 25$, $\inv{\sigma} = 14$, and $\maj{\sigma} = 21$, so: 
     $$(\Delta I, \Delta J ) = (1,4) .$$ 
     This computation agrees with Lemma~\ref{lem::insertiona_lemma}, since $(n+1 - k) = 8 + 1 - 6 = 3$, and $e_6(\pi) = 1$. The fact that $e_6(\pi) = 1$ may be seen quickly by using Remark~\ref{rem::using_blob_diagrams_to_compute_e_k} to compute $g_{\pi}(v)$ for $v < 6$. Indeed, Figure~\ref{fig::example_of_e_k_using_blob_diagrams} shows the blob diagram of $\pi = 42631875$. Using the algorithm described in Remark~\ref{rem::using_blob_diagrams_to_compute_e_k} to compute $g_{\pi}(4)$, we start with $4 \in B_6$, and find $6 \in B_7$ as the smallest element of $B_7$ strictly bigger than $4$, and finally $7 \in B_8$ as the smallest element in $B_8$ bigger than $6$. Since $B_8$ is the final blob, the algorithm terminates, and we compute that $g_{\pi}(4) = 7$. Since $7 \geq 4$, this value contributes to $e_6(\pi)$. Using this same algorithm to compute $g_{\pi}(v)$ for the remaining values $v \leq 6$, we obtain $g_{\pi}(2) = 5$,  $g_{\pi}(3) = 5$, $g_{\pi}(1) = 5$, and $g_{\pi}(5) = 5$. As all of these values are less than $k = 6$, we conclude that $v = 4$ is the only value that contributes to $e_6(\pi)$ and so $e_6(\pi) = 1$, as claimed. 
\end{ex}

Lemma~\ref{lem::insertiona_lemma} yields multiple interesting special cases. In the following, we characterize those insertions that leave $I(\pi)$ and $J(\pi)$ unchanged.

\begin{lem}
\label{lem::inserting_with_no_change}
    Consider $\pi \in S_n$, and consider $\pi \leftarrow k$ for some $k \in [n+1]$. Then $\Delta I = \Delta J = 0$ if and only if $k = 1$ or $k = n+1$. 
\end{lem}

\begin{proof}
We apply Lemma~\ref{lem::insertiona_lemma}. If $k = 1$, then $k$ is guaranteed to be less than or equal to $\pi_n$, so the first case of equation~\eqref{eq::Delta_I_Delta_J} applies and we obtain $(\Delta I, \Delta J) = (0,0)$. If $k = n+1$, then the second case of equation~\eqref{eq::Delta_I_Delta_J} applies. Since $e_k$ enumerates a subset $S \subseteq [n]$ of the indices of elements of $\pi$ whose value is less than $k$, we have that $e_k = 0$ since $S = \varnothing$.  Hence $(\Delta I, \Delta J) = (0, n+1 - n  - 1) = (0,0)$.

Conversely, suppose that $(\Delta I, \Delta J) = (0,0)$. Then we know from equation~\eqref{eq::Delta_I_Delta_J} that if $k$ is a lower insertion, $k$ must be equal to $1$. Moreover, if $k$ is an upper insertion, then since $e_k$ is nonnegative as a function of $k$, $\Delta J$ will be greater than $0$ unless $k = n+1$.
\end{proof}

For $\pi \in S_n$, we will refer to the insertions of the form $\pi \leftarrow 1$ and $\pi \leftarrow n + 1$ \defn{free insertions} since they leave $I(\pi)$ and $J(\pi)$ unchanged.

\GenFuncsAlmostValley

\begin{figure}
    \centering
    \includegraphics[width=\linewidth]{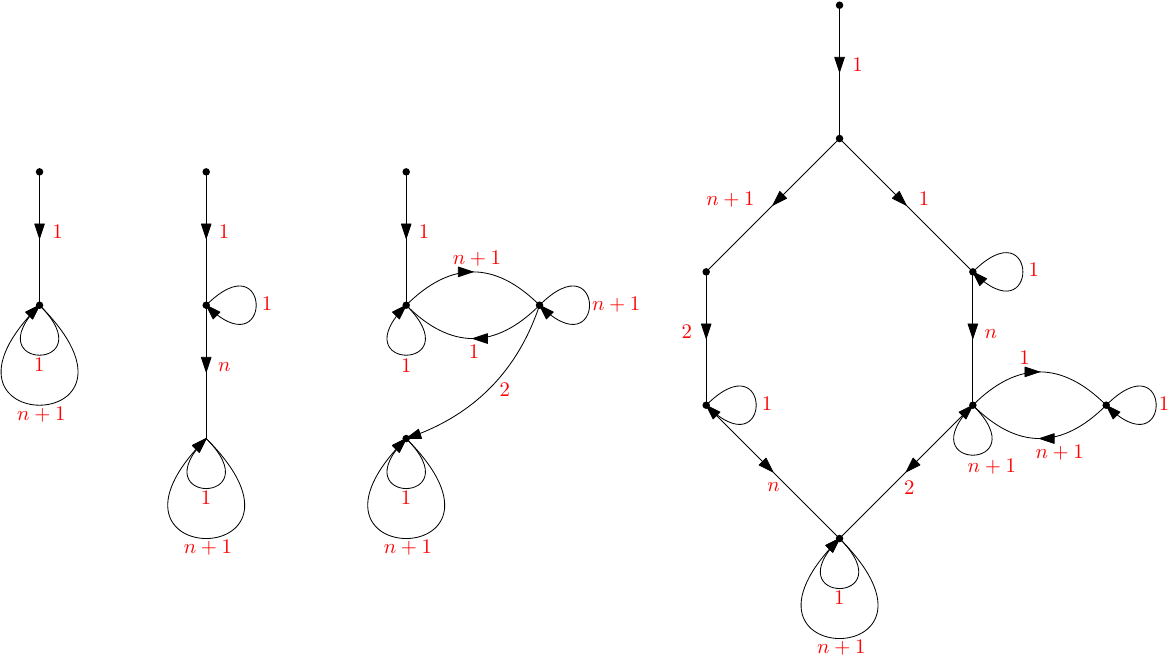}
    \caption{The graphs $G_{0,0}$, $G_{0,1}$, $G_{1,0}$, and $G_{1,1}$ in the proof of Theorem~\ref{thm::gen_functions_almost_valley_perms}.}
    \label{fig::graphs_for_transfer_matrix_method}
\end{figure}

\begin{proof}
    We use the transfer matrix method (c.f.\ \cite[Section 4.1]{EC1} ). We will do this by forming graphs whose states (that is, vertices) represent permutations $\pi$ of a fixed $(I(\pi), J(\pi))$ value (with multiple vertices being allowed to have the same values of $I(\pi)$ and $J(\pi)$), and whose edges represent upper or lower insertions into $\pi$. In this way, a permutation $\pi \in S_n$ will be represented by a path of length $n$ along the edges of the graph; such a path consists exactly of the sequence of upper and lower insertions it took to build $\pi$ from the empty permutation. 
    
    We claim that the graphs $G_{0,1}$, $G_{1,0}$, and $G_{1,1}$ of Figure~\ref{fig::graphs_for_transfer_matrix_method} are transfer graphs that produce the generating functions $V_{0,1}$, $V_{1,0}$, and $V_{1,1}$, respectively. 

    To begin, first note that every such graph will necessarily require an edge that represents inserting $1$ into the empty permutation. From here, we approach the proof by cases.

    \begin{enumerate}[(i)]
     %Case (0,1)
        \item  \label{proof_case_0_1} First suppose that $(I,J) = (0,1)$. In this case, any permutation $\pi$ of length $n$ must be built from some sequence of $n-1$ free insertions, zero lower insertions, and exactly one upper insertion of the form $(\pi_1\dots\pi_k \leftarrow k)$ for some $k \leq n$. However, from Lemma~\ref{lem::insertiona_lemma} we know that not every upper insertion of the form $\pi_1\dots\pi_k \leftarrow \overline{2})$ is permitted, as some may give $e_k \neq 0$. In particular, we know from \Cref{prop::raj_equals_inv} that for $I(\pi) = 0$, $\pi$ must be dominant and therefore contain no $132$ sub-patterns. In terms of insertions, this means that---even though insertions of the form $(\pi_1\dots\pi_k \leftarrow \overline{1})$ are free insertions---we can never have an insertion of the form $(\pi_1\dots\pi_k \leftarrow \overline{1})$  followed by an insertion of the form  $\pi_1\dots\pi_{\ell} \leftarrow \overline{2})$ as such a sequence would form a $132$ and consequently increase $I(\pi)$. Hence permutations contributing to $V_{0,1}$ are necessarily constructed out of inserting a sequence of $1$'s, followed by inserting one $\overline{1}$, followed by any sequence of free insertions $\leftarrow 1$ or $\leftarrow \overline{1}$, such that the total number of insertions equals $n$. Thus, such permutations are exactly the paths of length $n$ on $G_{0,1}$ of Figure~\ref{fig::graphs_for_transfer_matrix_method}. 
        %Case (1,0)
        \item \label{proof_case_1_0} Next, suppose that $(I,J) = (1,0)$. In this case, we see that any permutation $\pi$ contributing to $V_{1,0}(x)$ will necessarily be built out of a sequence of $n - 1$ free insertions, and exactly one lower insertion. This time, since the resulting permutation must in particular be a fireworks permutation, we must avoid creating the pattern $3 - 12$. Out of the possible sequences of free insertions followed by inserting a $2$, followed by free insertions, the only sequence we must avoid is thus $(\pi_1\dots\pi_k \leftarrow 1 \leftarrow 2)$. All other sequences being permitted, we obtain the graph $G_{1,0}$ of Figure~\ref{fig::graphs_for_transfer_matrix_method}. 
        %Case (1,1)
        \item \label{proof_case_1_1} Finally, let $(I,J) = (1,1)$. This time there are three possible sub-cases: as we build $\pi \in S_n$ up by insertions, either:
        \begin{enumerate}
            \item we first  increase $J(\pi)$ and then we increase $I(\pi)$ \label{proof_subcase_increase_J(pi)}
            \item we  first increase $I(\pi)$  and then we increase $J(\pi)$ \label{proof_subcase_increase_I(pi)}, or
            \item we increase $I(\pi)$ and $J(\pi)$ at the same time (that is, a single insertion increases both $I(\pi)$ and $J(\pi)$ at the same time). \label{proof_subcase_increase_J_and_I_simultaneously}
        \end{enumerate} 
        
        In case~(\ref{proof_subcase_increase_J(pi)}), any sequences of insertions from case~(\ref{proof_case_0_1}) followed by any insertions of those from case~(\ref{proof_case_1_0}) are allowed, so the transfer graph describing these insertions will be the path composition of the corresponding graphs $G_{0,1}$ and $G_{1,0}$ (see the right branch of $G_{1,1}$ in Figure~\ref{fig::graphs_for_transfer_matrix_method}).
        
        In case~(\ref{proof_subcase_increase_I(pi)}) we see that any permutation $\pi$ built in this way will necessarily have the following sequence of insertions:
        \begin{equation}
        \label{eq::form_of_permutations_in_proof_1}
            1 \leftarrow \text{free insertions} \leftarrow 2 \leftarrow  \text{free insertions} \leftarrow \overline{2} \leftarrow \text{free insertions} 
        \end{equation}
        However it is no longer the case that the transfer graph is simply the path composition of $G_{1,0}$  and $G_{0,1}$.  Indeed, we claim that permutations $\pi$ arising from this case must be exactly of the form:
        \begin{equation}
        \label{eq::form_of_permutations_in_proof_2}
            1 \leftarrow \overline{1} \leftarrow 2 \leftarrow  1 \leftarrow 1 \leftarrow \dots \leftarrow 1\leftarrow \overline{2} \leftarrow \text{free insertions} 
        \end{equation}
        That is, permutations of the form $132 \leftarrow 1 \leftarrow 1 \leftarrow \dots \leftarrow 1 \leftarrow n$ followed by free insertions. Firstly, we note that any permutation of this form is allowed: if we denote $132 \leftarrow 1 \leftarrow 1 \leftarrow \dots \leftarrow 1 $  by $\mu$, then $\mu$ has only two blobs in its blob diagram, making it easy to compute $g_{\mu}(v) < k = n$ for every $v < k$, so $e_{n}(\mu) = 0$ and $n + 1 - k = 1$. Hence by Lemma~\ref{lem::insertiona_lemma}  the insertion $\mu \leftarrow 2$ gives  $(\Delta I, \Delta J) = (0,1)$ as desired; see Figure~\ref{fig::example_of_e_k_using_blob_diagrams} (Right).
        
        On the other hand, Lemma~\ref{lem::insertiona_lemma} implies that $\Delta(I)$ and $\Delta(J)$ are nonnegative for any insertion value $k$, so it suffices to check the minimal permutations $\pi$ that are of the form in equation~\eqref{eq::form_of_permutations_in_proof_1}, but not of the form in equation~\eqref{eq::form_of_permutations_in_proof_2}. There are only $4$ permutations of minimal length that satisfy this description, and they are:
        \begin{align*}
            1 \leftarrow \overline{1} \leftarrow \overline{1} \leftarrow 2 \leftarrow  \overline{2} &= 13425\\
            1 \leftarrow 1 \leftarrow \overline{1} \leftarrow 2 \leftarrow  \overline{2} &= 31425\\
            1 \leftarrow \overline{1} \leftarrow 2 \leftarrow \overline{1} \leftarrow  \overline{2}  &= 13245\\
            1 \leftarrow \overline{1}  \leftarrow 2 \leftarrow \overline{1} \leftarrow 1 \leftarrow  \overline{2}  &= 243516
        \end{align*}
        However, each of these permutations $\pi$ has $I(\pi) > 1$ or $J(\pi) > 1$, and so any permutation in this subcase must arise out of a sequence of insertions of the form in equation~\eqref{eq::form_of_permutations_in_proof_2}. These insertions are exactly described by the left branch of the graph $G_{1,1}$ shown in Figure~\ref{fig::graphs_for_transfer_matrix_method}.

        Finally, we note that case~(\ref{proof_subcase_increase_J_and_I_simultaneously}) is in fact not possible: by Lemma~\ref{lem::insertiona_lemma}, having $(\Delta I, \Delta J) = (1,1)$ implies that $e_k = 1$, which in turn implies (using the second component) that $k = n+1$. But we know from Lemma~\ref{lem::inserting_with_no_change} that $k = n+1$ is always a free insertion. Hence there is no insertion leading to $(\Delta I, \Delta J) = (1,1)$, which is why the transfer graph $G_{1,1}$ of Figure~\ref{fig::graphs_for_transfer_matrix_method} has only two paths from source to sink instead of three. 
        
    \end{enumerate}

\end{proof}

Using standard \textit{generatingfunctionology} \cite{wilf2014generatingfunctionology} to extract coefficients, we obtain the following corollary. We remark that equation~\eqref{eq::V_0_1_cardinality} may have also been deduced from Lemma~\ref{lem::form_of_valley_permutations_0_1}, though with more effort.
\begin{cor}
\label{cor::enumeration_of_almost_valley_perms}
    \begin{align}
        |V^{(n)}_{0,1}|  &= \begin{cases}
            0 &\text{for $n < 3$ }\\
            2^{n-2} - 1 & \text{for } n \geq 3
        \end{cases} \label{eq::V_0_1_cardinality}\\
        |V^{(n)}_{1,0}| &= \begin{cases}
            0 &\text{for $n < 3$ }\\
            2^{n-2}(n-1)& \text{for } n \geq 3
        \end{cases}\\
        |V^{(n)}_{1,1}| &= \begin{cases}
            0 &\text{for $n < 4$ }\\
            2^{n-4}(n-1) - 1& \text{for } n \geq 4
        \end{cases}
    \end{align}
\end{cor}

\begin{ex}
Corollary~\ref{cor::enumeration_of_almost_valley_perms} says that for $n = 6$, $|V^{(n)}_{0,1}| = 15$. The Rothe diagrams of the $15$ permutations contributing to this value may be seen in Figure~\ref{fig::Rothe_diagrams_of_perms_in_V_{0,1}^6}.  These are the same permutations we examined in \Cref{ex::example_of_permutations_in_V_0_1}.
\end{ex}

\begin{rem}
    We see the main use of Theorem~\ref{thm::gen_functions_almost_valley_perms} as being less about the values of $V_{0,1}(x)$, $V_{1,0}(x)$, and $V_{1,1}(x)$ themselves, and more about the recipe the proof gives for computing $V_{i,j}(x)$ for arbitrary $i$ and $j$. Indeed, for fixed $i$ and $j$, a permutation contributing to the coefficient of $x^n$ in $V_{i,j}(x)$ must be made out of at most $i$ lower insertions and at most $j$ upper insertions. Indeed, such a permutation may only be built out of lower insertions $k \in \{1, \dots , i \} $ and upper insertions $k \in \{n+1 - j, \dots, n+1\}$. Hence the transfer matrix method may always be used to compute these generating functions $V_{i,j}(x)$, albeit with increasingly complicated transfer graphs. 
\end{rem}

This leads us to make the following conjecture.

\begin{figure}
    \centering
    \includegraphics[width=\linewidth]{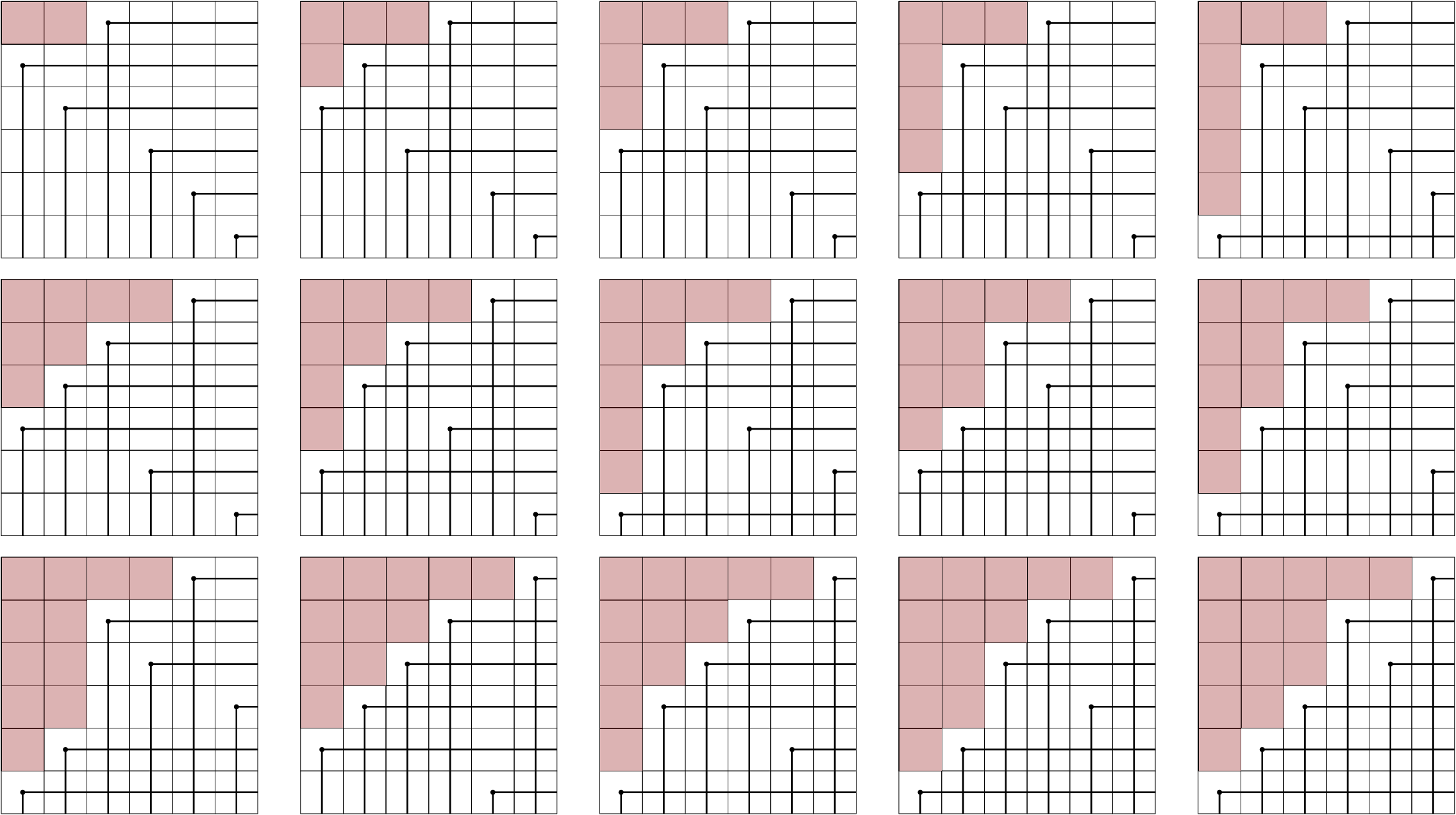}
    \caption{The Rothe diagrams of the $15$ permutations in $\mathcal{V}_{0,1}^{(6)}$. }
    \label{fig::Rothe_diagrams_of_perms_in_V_{0,1}^6}
\end{figure}

\ConjecturedRationalGenFuncs

\begin{rem}
\label{rem::proof_sketch_of_conjecture}
    A natural approach to proving Conjecture~\ref{conj::rational_gen_funcs} is to find a family of graphs for which the transfer matrix method of \cite[Section 4.1]{EC1} will quickly apply. In particular, if the family of directed graphs found has  $i$ nodes with double self-loops, $j$ nodes with single self-loops, and no other directed cycles, then the conjecture follows immediately. The first few conjectured generating functions are shown in Table~\ref{tab::generating_functions_F_m_k}, with the functions being computed using the CFiniteSequences package in SageMath.
\end{rem}

\begin{table}[]
\renewcommand{\arraystretch}{2.0} 
    \centering
    \begin{tabular}{c|ccccc}
        $V_{i,j}(x)$ & 0& 1& 2& 3 & 4\\
        \hline
         0 & $\frac{x-1}{2x-1}$& \multicolumn{1}{l|}{$\frac{x^3}{(2x - 1)(x-1)}$}&  $\frac{x^4(2x - 3)}{(2x-1)(x-1)^2}$ & $\frac{4x^2 - 9x + 6}{(2x-1)(x-1)^3}$ & $\frac{(2x-3)(4x^3 - 6x^2 + 2x +1)}{(2x - 1)(x - 1)^4}$\\ 
         1 & $\frac{x^3}{(2x-1)^2}$& \multicolumn{1}{l|}{$\frac{x^4(3x -2)}{(2x - 1)^2(x-1)}$ } & $\frac{x^4(4x^3 - 10x^2 + 3x + 1)}{(2x-1)^2(x-1)^2}$ &  &\\\cline{2-3} 
         2 & $\frac{x^4(5x - 3)}{(2x - 1)^3}$& & &  &\\ 
    \end{tabular}
    \caption{Generating functions $V_{i,j}(x)$ for some values of $i$ and $j$. The functions $V_{i,j}(x)$ for $(i,j) \in \{0,1\}^2$ are proven in Theorem~\ref{thm::gen_functions_almost_valley_perms}. The functions $V_{i,j}(x)$ for $(i,j)$  outside of this range are conjectural only; they were produced by assuming the generating functions are rational and using the package \textit{CFiniteSequences}  in Sage.}
    \label{tab::generating_functions_F_m_k}
\end{table}

\section{Acknowledgments}
We are incredibly grateful to Alejandro Morales, Anna Weigandt, Oliver Pechenik, and Karola M\'esz\'aros for insightful conversations and feedback. This work was facilitated by computer experiments using Sage~\cite{sagemath} and its algebraic combinatorics features
developed by the Sage-Combinat community~\cite{Sage-Combinat}.

\subsection{Statement on Use of Generative AI} 

The statement of Lemma~\ref{lem::insertiona_lemma}, together with the  proof, came out of asking ChatGPT 5.1 Sol to solve Conjecture~\ref{conj::rational_gen_funcs}. All other results and proofs (including Conjecture~\ref{conj::rational_gen_funcs} and the idea of using the transfer matrix method) are the work of the authors, sans generative AI. The text throughout the manuscript is written and edited without generative AI.

\printbibliography

\end{document}